\documentclass{article}
\usepackage[margin=1in]{geometry}
\usepackage{multirow}
\usepackage{graphicx} 
\usepackage{amsmath,amsfonts,amssymb, mathtools, amsthm,mathrsfs}
\usepackage{tikz} 
\usetikzlibrary{calc}
\usepackage{tikz-cd}
\usepackage{array}
\usepackage{url}
\usepackage[algo2e,vlined,ruled,linesnumbered]{algorithm2e} 
\SetKwIF{If}{ElseIf}{Else}{if}{}{else if}{else}{end if}%
\SetKwFor{While}{while}{}{end while}%
\SetKwFor{For}{for}{}{end for}%
\DontPrintSemicolon
\usepackage{algorithm}
\usepackage[hidelinks]{hyperref}
\usepackage[normalem]{ulem}
\usepackage[table]{xcolor}
\usepackage[capitalize,nameinlink,noabbrev]{cleveref}
\usepackage{booktabs}

\definecolor{piv}{HTML}{DDD0F2}   
\definecolor{rm}{HTML}{FCE0E6}    
\definecolor{rmpiv}{HTML}{F090A8} 

\definecolor{gry}{HTML}{E5E7EB}  

\newcolumntype{C}{>{\centering\arraybackslash}p{1.4em}}
\newcolumntype{R}{>{\columncolor{rm}}C}

\newcommand{\Rmat}[6][R]{%
  \begin{scope}[every node/.style={text height=1.5ex, text depth=.25ex, inner sep=0pt}]
  \if\relax\detokenize{#5}\relax\else
    \foreach \c/\r in {#5} {
      \fill[piv] (\c,\r) rectangle ++(1,1);
      \node at (\c+.5,\r+.5) {1};
    }
  \fi
  \foreach \c/\r in {#6} \node at (\c+.5,\r+.5) {1};
  \foreach \s [count=\i from 0] in {#2} {
    \node at (\i+.5,-.6) {\s};
    \node at (-.75,\i+.5) {\s};
  }
  \node at (-.75,-.6) {$#1$};
  \draw (-1.5,0) -- (#3,0) (0,-1.2) -- (0,#3);
  \foreach \k in {#4} \draw (-1.5,\k) -- (#3,\k) (\k,-1.2) -- (\k,#3);
  \end{scope}
}
 
\newcommand{\RD}{%
  \Rmat{a,b,c,d,ab,bc,ac,cd,bd}{9}{4}{4/1, 5/2, 7/3}{4/0, 5/1, 7/2}
  \node[font=\normalsize] at (10.05,3.9) {$=$};
  \begin{scope}[shift={(12.6,0)}]
    \Rmat[D]{a,b,c,d,ab,bc,ac,cd,bd}{9}{4}{}
      {4/0, 4/1, 5/1, 5/2, 6/0, 6/2, 7/2, 7/3, 8/1, 8/3}
  \end{scope}
}
\usepackage{bm}
\usepackage[ruled,vlined,linesnumbered]{algorithm2e}

\newcommand{\define}[1]{{\bf \boldmath{#1}}}
\newcommand{\row}[2]{\ensuremath{#1[#2,\ast]}}
\newcommand{\col}[2]{\ensuremath{#1[\bullet,#2]}}
\newcommand{\submat}[3]{\ensuremath{#1[\geq#2,\leq#3]}}

\newcommand{\coladd}[3]{\ensuremath{\col{#1}{#3} \leftarrow \col{#1}{#2} + \col{#1}{#3}}}

\newcommand{\filt}{\ensuremath{\mathcal{F}}}

\newcommand{\str}[1]{\ensuremath{\star(#1)}}
\newcommand{\lowp}[1]{\mathrm{low}\left(#1\right)}
\newcommand{\lowpM}[2]{\mathrm{low}_{#1}\left(#2\right)}

\usepackage{xspace}
\newcommand{\cosirup}{\texttt{CoF-SiRUP}\xspace}
\newcommand{\sirup}{\texttt{SiRUP}\xspace}
\newcommand{\SBA}{\texttt{SBA}\xspace}
\newcommand{\NRC}{\texttt{NRC}\xspace}
\newcommand{\phat}{\texttt{PHAT}\xspace}
\newcommand{\ripser}{\texttt{ripser}\xspace}
\newcommand{\Oineus}{\texttt{Oineus}\xspace}

\SetKwInput{KwData}{Input}
\SetKwInput{KwResult}{Output}
\SetKwBlock{Loop}{loop}{end loop}
\SetKwFunction{ELZ}{ELZ}
\SetKw{Break}{break}
\SetKw{Return}{return}
\SetKwFunction{low}{low}
\SetKwFunction{restore}{restore}
\SetKwFunction{AddInto}{AddInto}
\SetKwFunction{piv}{piv}
\SetKwProg{Fn}{Function}{:}{end}
\SetArgSty{textnormal}
\DontPrintSemicolon 

\newtheorem{theorem}{Theorem}
\newtheorem{lemma}{Lemma}

\newtheorem{definition}{Definition}
\newtheorem{example}{Example}
\newtheorem{proposition}{Proposition}
\newtheorem{remark}{Remark}
\makeatletter
\renewcommand{\nllabel}[1]
{{\let\@currentlabel\algocf@currentlabel
		\let\@currentcounter\algocf@currentcounter
		\label{#1}}}%

\renewcommand{\algocf@nl@sethref}[1]{%
	\renewcommand{\theHAlgoLine}{\thealgocfproc.#1}%
	\hyper@refstepcounter{AlgoLine}%
	\gdef\algocf@currentlabel{#1}%
	\gdef\algocf@currentcounter{AlgoLine}%
}%
\makeatother

\title{Remaking left-to-right barcode reductions}
\author{Jake Cordes \and Barbara Giunti \and J\=anis Lazovskis \and Arnur Nigmetov \and Gregory Roek}
\date{}

\begin{document}

\maketitle

\begin{abstract}
Given a (co)boundary matrix, there are common reduction procedures that produce the barcode of its underlying filtration via matrix reduction.
These procedures are each well-suited for different contexts, but the resulting reduction may need to be updated when different needs arise, such as recovering representative cycles or updating the underlying filtration. 
In this paper, we provide two algorithms to tackle these issues. 
The first, \cosirup, is the cohomological version of \sirup, and given a coboundary matrix that was reduced using left-to-right additions and a set of simplices removed from the filtration, it efficiently updates the reduced matrix accordingly. 
The second algorithm restores the representative (co)cycles of a left-to-right reduced (co)boundary matrix to be the ones that would be obtained using the standard barcode reduction.
A necessary condition for both algorithms is that only left-to-right column operations have been performed during reduction. 
We also test the efficiency of these algorithms with a series of experiments comparing them to existing methods and recomputation from scratch, demonstrating better results in standard settings.
\end{abstract}

\section{Introduction}\label{sec:intro}

Persistence theory is a discipline at the intersection of mathematics, computer science, and data analysis with hundreds of practical applications \cite{DONUT}. 
Despite its growing popularity in data analysis, one of the bottlenecks for more widespread use is its computational cost: computing $1$-parameter persistent homology for thousands of points already requires substantial computing resources. 
To address this shortcoming, there is a growing body of work on updating an already computed barcode, avoiding repeated steps to reduce computational cost \cite{vines_and_vineyards,dey2022updating,pruning,luo2023accelerating}.
In this context, one assumes to have an already computed decomposition $R=DV$ for a (co)boundary matrix $D$, and wishes to produce the decomposition when one or more of $R$, $D$, $V$ has a prescribed change, without performing a full reduction.

We focus on two such updates: the first one takes as input a reduced \emph{coboundary matrix} and a set of simplices $\mathcal{L}$ and outputs the reduced coboundary matrix of the filtration with the set $\mathcal{L}$ removed. 
This is the cohomological version of \sirup \cite{pruning}, and is therefore called \cosirup (\textbf{Co}homological \textbf{F}iltered\textbf{-Si}mplicial \textbf{R}emoval \textbf{U}pdate \textbf{P}rocedure).
We remark that, perhaps surprisingly, it is not simply the dualized version of \sirup: for example, it does not require the matrix $V$ as input (a considerable advantage computationally and memory-wise), and the set of columns that need to be updated does not coincide with the appropriately dualized set used by \sirup \cite{pruning}.
Currently, \cosirup is restricted to left-to-right reductions, i.e., reductions where $V$ is upper-triangular.

The second update focuses on recovering the properties of a specific type of decomposition, in particular its representative cycles. 
Indeed, while any barcode reduction $R' = DV'$ recovers the barcode, downstream applications can depend on the \emph{exact} matrices $R, V$ produced by \SBA \cite{ELZ2002}.
A key motivation comes from topological optimization~\cite{big_steps}: differentiating a loss on a persistence diagram solely through the persistence pairing backpropagates gradients to at most two simplices per bar, causing optimization to progress one bottleneck simplex at a time.
Nigmetov and Morozov~\cite{big_steps} showed that under an idealized gradient flow moving a diagram point's birth or death coordinate to a target value, the exact set of simplices displaced by the flow --- the \emph{critical set} --- is read off from the canonical \SBA decomposition $R = DV$ and $U = V^{-1}$ of the boundary and coboundary matrices (specifically, thresholded supports of columns of $V$ and rows of $U$).
Backpropagating through critical sets distributes gradients across entire cycles and chains rather than isolated simplex pairs, reducing optimization steps by an order of magnitude~\cite{big_steps}.
However, faster reduction strategies --- such as shared-memory parallel reductions, clearing with $V$-tracking, or sparsifying left-to-right variants \cite{keepingitsparse}--- produce left-to-right decompositions $R' = DV'$ whose columns generally differ from \SBA($D,V$).
Also this second update requires left-to-right reduction, and we demonstrate the necessity of this hypothesis for both algorithms with counterexamples. 

In addition to the pseudocode and the proof of their correctness, we included several experiments testing their performance. 
\cosirup proved to be faster than \sirup on all instances, most likely because it does not need the matrix $V$, which increases memory usage and slows down computation. 
We compared it also with recomputing from scratch using \ripser \cite{bauer2021ripser}: in this case, as expected, \cosirup is competitive up to the point at which too large a fraction of the simplices are removed, at which point the size of the filtration makes it more efficient to recompute from scratch (see \cref{sec:cosirup_experiments} and \cref{apx:growing_removed}). 
We also show that, on random, unstructured inputs, recomputing from scratch is often the most efficient strategy, even if these inputs are rarely seen in practice (see \cref{apx:cof_dense}).

We tested the restoring of the \SBA decomposition on matrices obtained from the \emph{exhaustive} reduction \cite{Edel-Olsb,linkingnumbers,CZ05} and a random left-to-right reduction, showing that for the first, our method is always faster, but the more extra, random left-to-right additions are performed, the more recomputing \SBA from scratch is advantageous. 
We also test restoring algorithms that apply right-to-left column additions, and show that they do not always produce the proper representative cycles.
These experiments are in \cref{apx:rlt}.

\section{Preliminaries}\label{sec:prelims}

We briefly introduce some relevant terminology, referring the reader to \cite{dey_wang_2022,hatcher2002algebraic} for broader and more contextual definitions. 
Given a set $V$, a $k$-simplex over $V$ is a subset of $V$ of cardinality $k+1$. 
A \define{simplicial complex} $K$ is a (in our setting, finite) set of \define{simplices} $\sigma$, such that whenever $\tau \subseteq \sigma \in K$, it must also be that $\tau \in K$. 
If $\sigma\subset\tau$ are simplices, then $\sigma$ is called a \define{face} of $\tau$ and $\tau$ a \define{coface} of $\sigma$. 
Given a simplex $\sigma$ in a simplicial complex $K$, the symbol $\str{\sigma}$ denotes the set given by $\sigma$ and all its cofaces in $K$. 
We note that, for any $\sigma\in K$, $K\setminus\str{\sigma}$ is again a simplicial complex.
A \define{filtration} $\mathcal F$ of a simplicial complex $K$ is a sequence $\emptyset \subseteq \cdots \subseteq K$ of simplicial complexes, and for our context we assume the \define{simplexwise} filtration, for which every step in the filtration is the same as the previous one, but with exactly one more simplex.  
For this reason, we will denote the simplices in the filtration by their indices, i.e., by the step of the filtration in which they enter. 
Throughout, $N$ is the number of simplices, and $n$ is the number of vertices, so $N\in [n,2^n]$.
Given a filtration of a simplicial complex $K$ with $N$ simplices, its \define{boundary matrix} $D$ is an $N\times N$ matrix, with row $i$ and column $i$, for $i \in \{0,1,...,N-1\}$, representing the simplex $\sigma_i$ that appears first at the $i$th step of the filtration $\mathcal F$.
A boundary matrix has the property that $D[i,j] = 1$ if $\sigma_i$ is a codimension 1 face of $\sigma_j$, and 0 otherwise.
Similarly, the \define{coboundary matrix} $D$ is an $N\times N$ matrix for which $D[i,j] = 1$ if $\sigma_j$ is a codimension 1 face of $\sigma_i$, and 0 otherwise. 
The boundary and coboundary matrices are antitransposes of each other (when the simplices are ordered by their entrance time), and we use the same symbol for both, specifying (lack of) choice from context. 
Given a (co)boundary matrix $D$ and column $j$ of it, denoted $\col{D}{j}$, the symbol \define{$\lowp{j}$} or \define{$\lowpM{D}{j}$} denotes the row index of the lowest non-zero element in $\col{D}{j}$ (with $\lowp{j}=-1$ if $\col{D}{j} = 0$). 
The \define{persistence diagram} or \define{barcode} of a filtration $\mathcal F$ is the multiset of \define{pivot pairs} $(i=\lowp{j},j)$ such that $R[i,j]$ is a pivot in the decomposition $D=RV$, where $R$ is in reduced row echelon form, together with the pairs $(i,-)$ for all zero columns $i$ in $R$ such that $i$ is not a pivot of any column $j$ in $R$. 
We say that a matrix $M$ is \define{upper-triangular} if $M[i,j]=0$ for all $i<j$, and \define{unit upper-triangular} if, in addition, $M[i,i]=1$ for all $i$. 
Throughout the work, we will restrict to the field $\mathbb{Z}_2$. 
We recall that, over $\mathbb{Z}_2$, an upper-triangular matrix is invertible if and only if it is unit upper triangular.
Given an $N\times N$ matrix $M$, we denote by the symbol \define{$M[\geq i, \leq j]$} the $(N-i\times j+1)$-submatrix of $M$ given by rows $i,i+1,\dots, N-1$ and columns $0,1,2,\dots,j$. 


\begin{algorithm2e}[hbt!]
\caption{Standard Barcode Algorithm (\SBA) \cite{ELZ2002}}
\label{alg:SBA}
\KwData{$N \times N$ matrix $D$}
\KwResult{Reduced matrix $R$, operations matrix $V$}
\vspace{2mm}
    $R \leftarrow D$ \;
    $V \leftarrow I_N$\nllabel{line_SBA_Vinit} \tcp*{the $N \times N$ identity matrix}
    \For{$j = 1, 2,\dots, N-1$\nllabel{line_SBA_for}}{
        \While{$\lowp{j} \neq -1$ and there exists $j' < j$ with $\lowp{j'}=\lowp{j}$}{
            \coladd{R}{j'}{j}\;
            \coladd{V}{j'}{j}\nllabel{line_SBA_Vupdate}
        }
    }
    \Return $R, V$
\end{algorithm2e}

\cref{{alg:SBA}} is the most common algorithm to obtain the barcode of a filtration, often executing computations only on $R$ when implemented.
\SBA also appears under other names, such as the ELZ algorithm (after
Edelsbrunner--Letscher--Zomorodian), the greedy reduction, or the lazy reduction.
In our work, we will not need \cref{line_SBA_Vinit} in \SBA.
As such, we will overload the call to this method as follows: \SBA$(D,V')$ will denote the call to \cref{alg:SBA} skipping \cref{line_SBA_Vinit} and using $V'$ in the for loop; \SBA$(D)$ will denote the call to the same algorithm but without \cref{line_SBA_Vinit,line_SBA_Vupdate} and only returning $R$; \SBA($j,D,V)$ will denote \SBA$(D,V)$ without \cref{line_SBA_for} (no loop); \SBA$(j,D)$ will denote \SBA$(D)$ also without \cref{line_SBA_for}.
In particular, \SBA$(j,D)$ and \SBA$(j,D,V)$ are simply the reductions of one column.

By \cite[Corollary 1]{keepingitsparse}, a reduction algorithm that produces matrices $R$ and $V$, so that $R=DV$ with a coboundary matrix $D$ of a filtration \filt~as input, will have produced the correct barcode for \filt~if and only if the ranks of the lower-left submatrices of $R$ and $D$ are the same. 

\begin{definition}
    Let $M$ be an $N\times N$ matrix. 
    For all $i,j=0,1\dots, N-1$, the \define{rolls (rank of a lower-left submatrix) $\bm{r(M)(i,j)}$} of $M$ are the integers
    \[
    r(M)(i,j) \coloneqq \textup{rank}(\submat{M}{i}{j})
    \]
    over all $(i,j)$, with the convention that $r(M)(i,j) = 0$ if either $i$ or $j$ is not in $\{0,1,...,N-1\}$.
    We say that a reduction algorithm with input $M$ and output $M'$ \define{preserves the rolls} if $r(M)(i,j)=r(M')(i,j)$ for all $i,j$.
\end{definition}

Hence a \define{barcode reduction} is a matrix reduction algorithm that preserves the rolls on a (co)boundary matrix.
We are interested in a specific class of reduction: if a barcode reduction had only left-to-right column additions, we will call it a \define{left-to-right barcode reduction}. 
Note that, if a barcode reduction is left-to-right, then its operations matrix $V$ is upper triangular.
We conclude with an observation that will support the proof of correctness of our first main algorithm.

\begin{lemma}
    \label{zero_implies_zero}
    Let $D$ be a coboundary matrix and $j$ for which $\col{D}{j} = 0$.
    Let $R$ be a reduced matrix of $D$ preserving the rolls.
    Then $\col{R}{j} = 0$.
\end{lemma}

\begin{proof}
    For contradiction, assume that $\col{R}{j}$ is non-zero.
    This means that $\lowp{j} = i\neq -1$ for some unique row index $i$, since $R$ is reduced.
    We claim that the algorithm producing $D$ from $R$ did not preserve the rolls. 
    To see this, examine the lower-left submatrices $\submat{D}{i}{j}$ and $\submat{R}{i}{j}$, and compare them with $\submat{D}{i}{j-1}$ and $\submat{R}{i}{j-1}$, respectively.
    The $j$th column of $\submat{D}{i}{j}$ is all zeros by hypothesis; hence, removing it does not change the rank: $r(D)(i,j) = r(D)(i,j-1)$.
    The $j$th column of $\submat{R}{i}{j}$ is the column $\col{R}{j}$ restricted to rows $i,\dots,N-1$, so it has exactly one $1$, in row $i$.
    Every other non-zero column of \submat{R}{i}{j} has its lowest entry in a row other than $i$, since $R$ is reduced.
    Hence, the sum of any two non-zero columns will have a lowest element in a row $i'\neq i$.
    Thus, the $j$th column is not in the span of the columns to the left of it, and $r(R)(i,j) = r(R)(i,j-1) + 1$.
    Since the reduction from $D$ to $R$ preserves the rolls by assumption, $r(D)(i,j-1) = r(R)(i,j-1)$.
    Therefore, $r(D)(i,j) = r(D)(i,j-1) = r(R)(i,j-1) = r(R)(i,j) - 1$, and so $r(D)(i,j) \neq r(R)(i,j)$, which contradicts the assumption.
\end{proof}

\section{\cosirup}\label{cofsirup}

The goal of this section is to present \cref{alg:CoF-SiRUP} and prove its correctness. 
For more context about updating barcodes after removal, including motivations, we refer to \cite{pruning}.
We assume that the list $L$ of simplices to be removed is the union of the stars of a collection of simplices, so that the filtration remains a filtration once we remove $L$.

\begin{algorithm2e}[hbt!]
\caption{\cosirup}
\label{alg:CoF-SiRUP}
\KwData{Reduced coboundary matrix $R$ and list of indices $L$ to be removed}
\KwResult{Updated reduced boundary matrix $R'$}
$R' \leftarrow R$ \;
\For{$i \in L$ in decreasing filtration order}{
    remove \row{R'}{i} and \col{R'}{i}\nllabel{line_CoF_removal}\\
    \If{$\exists$ a pivot pair $(i,j)$ }{
    \For{$k\geq j$ and $\dim(\sigma_k)=\dim(\sigma_j)$}{
        $R'\leftarrow$~\SBA$(k,R')$\nllabel{line_CoF_callSBA}
        }
    }
}
\Return{$R$}
\end{algorithm2e}

As the name suggests, \cosirup is the cohomological version of \sirup, from \cite{pruning}. 
However, the two algorithms differ considerably: \sirup requires the operations matrix $V$, and performs some updating operations only on a specific set of columns. 
On the other hand, \cosirup does not require the operation matrix $V$, which is a considerable advantage in practice, but it does assume that $V$ is upper-triangular. 
While \cosirup does not identify a subset of columns to be updated as in \sirup, it calls the \SBA (\cref{line_CoF_callSBA}) only if the simplex to be removed is positive and paired with a negative one; even then, \SBA is performed on the column corresponding to the paired negative simplex and the following columns in the same dimension.
Therefore, the call in \cref{line_CoF_callSBA} is much more efficient than performing the full reduction in practice, even if its asymptotic complexity is the same.

\begin{algorithm2e}[hbt!]
\caption{Naive Removal in Cohomology (NRC)}
\label{alg:NRC}
\KwData{Reduced coboundary matrix $R$, operations matrix $V$, list of indices $L$ to be removed}
\KwResult{Updated reduced matrix $R$, updated operations matrix $V$}
\vspace{2mm}
$R',V' \leftarrow R,V$ \;
\For{$i \in L$}{
    $A = \{j \colon V'[i,j] \neq 0, i \neq j\}$\nllabel{line_NRC_Adef}\;
    \For{$j \in A$\nllabel{line_NRC_for}}{
        \coladd{R'}{i}{j}\nllabel{line_NRC_Rup}\;
        \coladd{V'}{i}{j}\nllabel{line_NRC_Vup}
    }
    remove \row{R'}{i}, \col{R'}{i}, \row{V'}{i}, and \col{V'}{i}\;
    $R',V' \leftarrow$~\SBA$(R',V')$ \nllabel{line_NRC_callSBA}
    }
    \Return $R', V'$
\end{algorithm2e}

To prove the correctness of \cref{alg:CoF-SiRUP}, we leverage \cref{alg:NRC}.
The correctness of \cref{alg:NRC} can be seen directly: all operations involving any simplex to be removed are undone, then their corresponding rows and columns are removed, and finally the matrix is once again reduced using \cref{alg:SBA}. 
\medskip 

While \cref{alg:NRC} requires the operations matrix $V$, a strength of \cref{alg:CoF-SiRUP} is that is does not. 
Nevertheless, while proving the correctness of \cref{alg:CoF-SiRUP}, we will show the stronger statement that, if, \cref{alg:CoF-SiRUP} also removes row $i$ of $R',V'$ in \cref{line_CoF_removal}, and if \cref{line_CoF_callSBA} is changed to $R',V'\leftarrow$~\SBA$(j,R',V')$, the outputs still match the outputs of \cref{alg:NRC}.
With this adjustment, we prove that the outputs of \cref{alg:CoF-SiRUP} and \cref{alg:NRC} are the same: first we show (\cref{lemma:skip}) that by choosing an appropriate order on the simplices to be removed, their corresponding rows and columns can be removed from the matrices without further computation. 
Then we show (\cref{lemma:local}) that we may need to reduce (part of) the matrix only if the removed simplex is positive and non-essential. 

\begin{lemma}
    \label{lemma:skip}
    \cref{line_NRC_for,line_NRC_Adef,line_NRC_Rup,line_NRC_Vup} of \cref{alg:NRC} leave the matrices $R',V'$ unchanged, if $L$ is ordered in decreasing filtration order.
\end{lemma}

\begin{proof}
    Let $L=\{q_1, q_2, \dots, q_k\}$ be the indices of the simplices to be removed, ordered in decreasing filtration order (i.e., $q_1$ is the last simplex, among all simplices in $L$, to appear in the filtration).
    With this order we always remove maximal simplices, so the underlying object remains a simplicial complex at every step $i$.
    We prove the claim by induction on elements in $L$.
    
    By hypothesis, $\sigma_{q_1}$ is the highest-dimensional simplex with the highest filtration value to be removed.
    This means that in the first line of \cosirup, $q_1$ is the first to be removed.
    It also means that $\sigma_{q_1}$ has no higher-dimensional coface in the filtration.
    We claim that \col{D}{q_1} = 0 and \col{R}{q_1} = 0.
    Column $q_1$ is zero in $D$ because, by definition of a coboundary matrix, $D[y,q_1] = 1$ if $\sigma_y$ is a coface of $\sigma_{q_1}$.
    By construction, $\sigma_{q_1}$ has no coface, so $\col{D}{q_1} = 0$.
    Since column $q_1$ is zero in $D$ and $R$ is assumed to respect the rolls, by \cref{zero_implies_zero}, $\col{R}{q_1} = 0$.
    
    Assume now that when removing $\{q_{1}, \dots, q_{\ell-1}\}$ for some $\ell=2,\dots,k$, \cref{line_NRC_for,line_NRC_Adef,line_NRC_Rup,line_NRC_Vup} leave the matrix unchanged.
    If $\sigma_{q_\ell}$ has no higher-dimensional coface in $\filt$, then the claim follows by the same arguments as above.
    Thus, assume there exists a higher-dimensional simplex $\tau$ in $\filt$ such that $\sigma_{q_\ell}$ is a face of $\tau$.
    But since $\tau$ is higher dimensional, it has already been removed by the induction hypothesis and by the chosen ordering on $L$.
    Hence, \col{D}{q_\ell} is a zero column, and the claim follows again by the same arguments.
\end{proof}

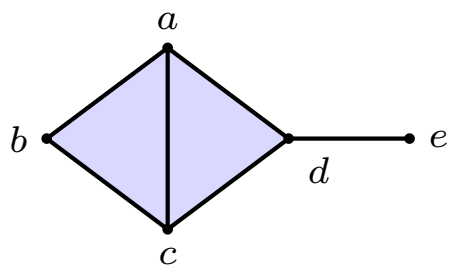
\begin{figure}[h]
\centering
\begin{tikzpicture}[every node/.style={font=\scriptsize}]
  \begin{scope}[scale=0.4, shift={(1.5,1)}]
  \coordinate (a) at (2,3);
  \coordinate (b) at (0,1.5);
  \coordinate (c) at (2,0);
  \coordinate (d) at (4,1.5);
  \coordinate (e) at (6,1.5);
  \fill[blue!15] (a) -- (b) -- (c) -- (d) -- cycle;
  \draw[thick] (a)--(b)--(c)--(d)--(a)--(c) (d)--(e);
  \foreach \v/\pos in {a/above, b/left, c/below, d/below right, e/right}
    {\fill (\v) circle (2.5pt) node[\pos] {$\v$};}
  \end{scope}
  \begin{scope}[x=0.5cm, y=-0.4cm, font=\scriptsize, shift={(11,-8)}]
  \Rmat{acd,abc,de,cd,ad,bc,ac,ab,e,d,c,b,a}{13}{2,8}
       {3/0, 5/1, 8/2, 9/4, 10/6, 11/7}
       {9/2, 9/3, 10/3, 10/5, 11/5}
  \end{scope}
  \begin{scope}[x=0.5cm, y=-0.4cm, font=\scriptsize, shift={(0,8)}]
  \foreach \k in {1,5,7,11} {
    \fill[rm] (\k,-1.2) rectangle (\k+1,13);
    \fill[rm] (-1.5,\k) rectangle (13,\k+1);
  }
  \foreach \c/\r in {5/1, 11/7}{\fill[rmpiv] (\c,\r) rectangle ++(1,1);}
  \Rmat{acd,abc,de,cd,ad,bc,ac,ab,e,d,c,b,a}{13}{2,8}
       {3/0, 8/2, 9/4, 10/6}
       {5/1, 11/7, 9/2, 9/3, 10/3, 10/5, 11/5}
  \coordinate (leftside) at (13*.5 cm,0);
  \end{scope}
  \begin{scope}[x=0.5cm, y=-0.4cm, font=\scriptsize, shift={(17,8)}] 
  \coordinate (rightside) at (-1.5*.5 cm,0);
    \Rmat{acd,de,cd,ad,ac,e,d,c,a}{9}{1,5}
         {2/0, 5/1, 6/3, 7/4}
         {6/1, 6/2, 7/2}
  \end{scope}
  \node[font=\normalsize] at ($(leftside)!.5!(rightside)$) {$\Longrightarrow$};
\end{tikzpicture}
\caption{A comparison of the reduced matrix $R$ of a filtered simplicial complex (top) and the same without the star of the 0-simplex $b$ (bottom). Pivot pairs are emphasized in the matrices.}
\label{fig_direct_removal}
\end{figure}

\begin{example}\label{ex_no_reduction_needed}
    Let $\mathcal{K}$ be the simplicial complex in \cref{fig_direct_removal} (top left) with reduced coboundary matrix produced by \SBA in \cref{fig_direct_removal} (top right).
    If we remove \str{b} in reverse filtration order, no pivots are affected, and no column additions need to be done to update the reduction, as shown in \cref{fig_direct_removal} (bottom).
\end{example}

\begin{lemma}
    \label{lemma:local}
    Let $D$ be the coboundary matrix for \filt~and $R=DV$ a reduction of $D$ preserving the rolls, with $V$ upper-triangular.
    Let $\sigma_i$ be a maximal simplex in $\filt$. 
    Let $R\hat{i}$ (respectively, $D\hat{i}$ and  $V\hat{i}$) be $R$ (respectively, $D$ and $V$) with the $i$th row and column removed, and $R'$ be the output of \SBA$(R\hat{i})$.
    Then
    \begin{enumerate}
        \item $R\hat{i}=D\hat{i}V\hat{i}$ \label{local1}, and
        \item $\lowpM{R'}{k}\neq\lowpM{R\hat{i}}{k}$ only if there exists a column $j$ such that $\lowpM{R\hat{i}}{j}=i$ and $k\geq j$, for $\dim(\sigma_k)=\dim(\sigma_j)$.\label{local3}
    \end{enumerate}
\end{lemma}

\begin{proof}
    For any $j \neq i$, we have that
    \begin{equation}
    \col{R}{j} = \sum_a \col{D}{a}V[a,j] = \sum_{a \neq i} \col{D}{a}V[a,j],
    \end{equation}
    where the second equality follows as $\col{D}{i} = 0$.
    Deleting row and column $i$ on both sides gives
    \begin{equation}
    \col{R\hat{i}}{j} = \sum_a \col{D\hat{i}}{a}V\hat{i}[a,j],
    \end{equation}
    proving \ref{local1}.
    To show \ref{local3}, first we note that if $\sigma_i$ is a negative simplex, then its row contains no pivots, and removing its column has no effect on the uniqueness of the pivots of other columns.
    We thus assume $\sigma_i$ is a positive simplex. 
    If $\sigma_i$ corresponds to a homological class that never dies in the filtration (that is, an essential class), then there is no column $j$ such that $\lowp{j}=i$. 
    Hence, removing row $i$ does not modify the pivots. 
    It remains to study the case in which $\sigma_i$ is positive, and there exists $j$ such that $\lowp{j}=i$. 
    Since the matrix $R'$ was reduced by hypothesis, all columns to the left of column $j$ are reduced. 
    However, after we remove row $i$, column $j$ may get a new pivot in the same row as a pivot of another column. 
    Therefore we need to reduce $j$ and all the columns to its right.
    
    We conclude the proof by observing that, by \SBA, no column $j$ is ever added to column $i$, when $\dim(\sigma_i) \neq \dim(\sigma_j)$.
\end{proof}

\cref{ex_no_reduction_needed} shows why \ref{local3} is a necessary but not sufficient condition for the pivot to be different.
\cref{ex_uppertriang_nec} shows why requiring $V$ to be upper-triangular in \cref{lemma:local}, and thus in \cref{cofsirup_valid}, is necessary. 

\begin{example}\label{ex_uppertriang_nec} 
Consider a simplicial complex with vertices $\{a,b,c\}$ and edges $\{bc,ab\}$. 
With a chosen filtration and corresponding coboundary matrix $D$, reduce the matrix by \SBA, then we perform a right-to-left column addition that preserves the rolls but breaks the upper-triangularity of V:
\[
\begin{tikzpicture}[x=0.45cm, y=-0.38cm, font=\footnotesize]
  \begin{scope}
  \Rmat[D]{bc,ab,a,b,c}{5}{2}{}
       {2/1, 3/0, 3/1, 4/0}
 
  \node at (6.75,2.5) {$\Longrightarrow$};
  \node[font=\tiny] at (6.75,1.1) {$b \leftarrow b+a$};
  \node[font=\tiny] at (6.75,1.8) {$c \leftarrow c+b$};
  \begin{scope}[shift={(10,0)}]
    \Rmat{bc,ab,a,b,c}{5}{2}
         {2/1, 3/0}
         {}
  \end{scope}
  \node at (16.75,2.5) {$\Longrightarrow$};
  \node[font=\tiny] at (16.75,1.8) {$a \leftarrow a+b$};
  \begin{scope}[shift={(20,0)}]
    \Rmat[R']{bc,ab,a,b,c}{5}{2}
         {2/1, 3/0}
         {2/0}
  \end{scope}
  \end{scope}
  \begin{scope}[shift={(0,8)}]
    \Rmat[I]{bc,ab,a,b,c}{5}{2}{}
         {0/0, 1/1, 2/2, 3/3, 4/4}
  \begin{scope}[shift={(10,0)}]
    \Rmat[V]{bc,ab,a,b,c}{5}{2}{}
         {0/0, 1/1, 2/2, 3/2, 3/3, 4/2, 4/3, 4/4}
  \end{scope}
  \begin{scope}[shift={(20,0)}]
    \foreach \c/\r in {2/3} \fill[gry] (\c,\r) rectangle ++(1,1);
    \Rmat[V']{bc,ab,a,b,c}{5}{2}{}
         {0/0, 1/1, 2/3, 3/2, 3/3, 4/2, 4/3, 4/4}
  \end{scope}
  \end{scope}
\end{tikzpicture}
\]
If we now remove $ab$ as in \cref{cofsirup}, we obtain the matrix
\begin{equation}
  \begin{tikzpicture}[x=0.45cm, y=-0.38cm, font=\footnotesize, baseline=-1cm]
  \Rmat[R'']{bc,a,b,c}{4}{1}
       {1/0}
       {}
  \end{tikzpicture} \, ,
\end{equation}
which does not produce the correct barcode of the simplex $\{a,b,c,bc\}$ (for any filtration).
\end{example}

\begin{theorem}
    \label{cofsirup_valid}
    Let $D$ be the coboundary matrix of \filt and $R=DV$ a reduction of $D$ preserving the rolls, with $V$ upper triangular, and $\{\theta_1, \theta_2, \dots, \theta_h\} \subseteq \filt$ a collection of simplices.
    Let $\mathcal{L} = \bigcup_{i=1}^h$\str{\theta_i} $\subseteq \mathcal{K} = \{\sigma_0, \sigma_1, \dots, \sigma_{N-1}\}$, ordered by decreasing filtration value, and let $L \subseteq \{0, 1, \dots, N-1\}$ be the indices of the simplices in $\mathcal{L}$.
    Then $R',V'=$ \cosirup($R,V,L$) are such that $R'=D'V'$ and $D'$ is the coboundary matrix for $\filt\setminus\mathcal{L}$.
\end{theorem}
\begin{proof}
    We prove the statement by showing that \cosirup$(R,V,L)=$ \NRC$(R,V,L)$.
    Let $i \in L$ be an index to be removed, such that all $z \in L$ with $z<i$ (that is, simplices with higher filtration value) have already been removed.
    By \cref{lemma:skip}, \cref{line_NRC_for,line_NRC_Adef,line_NRC_Rup,line_NRC_Vup} do not modify the matrices. 
    If no pivot pairs were removed, then the matrix $R$ is reduced. 
    Otherwise, both \cref{line_NRC_callSBA} in \cref{alg:NRC} and \cref{line_CoF_callSBA} in \cref{alg:CoF-SiRUP} will reduce the matrix from the column in the pivot pair, as a consequence of \cref{lemma:local}, and the claim follows.
\end{proof}

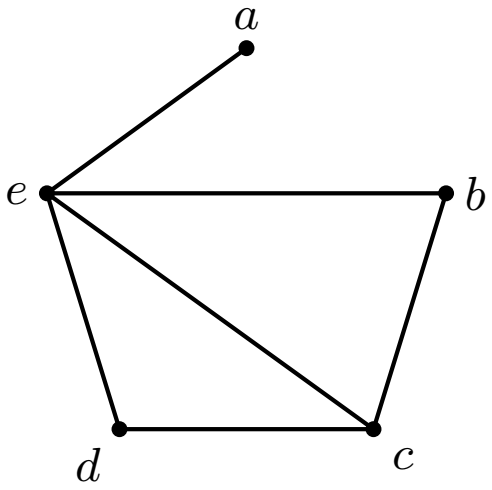
\begin{figure}[h]
\centering
\begin{tikzpicture}
  \begin{scope}[scale=0.6, every node/.style={font=\small}]
  \coordinate (a) at (3,5.3);
  \coordinate (b) at (5.2,3.7);
  \coordinate (c) at (4.4,1.1);
  \coordinate (d) at (1.6,1.1);
  \coordinate (e) at (0.8,3.7);
  \draw[thick] (a)--(e)--(b)--(c)--(d)--(e)--(c);
  \foreach \v/\pos in {a/above, b/right, c/below right, d/below left, e/left}
    {\fill (\v) circle (2.5pt) node[\pos] {$\v$};}
  \end{scope}
  \begin{scope}[x=0.5cm, y=-0.4cm, font=\footnotesize, shift={(11,-9)}]
  \Rmat[D]{bc,ce,be,ae,cd,de,e,d,c,b,a}{11}{6}{}
       {6/1, 6/2, 6/3, 6/5, 7/4, 7/5, 8/0, 8/1, 8/4, 9/0, 9/2, 10/3}
  \end{scope}
\end{tikzpicture}
\caption{A simplicial complex (left) and a coboundary matrix of a filtration (right), from \cref{ex_why_dualizing_doesnt_work}.}
\label{fig_complex_nodual}
\end{figure}

\begin{example}\label{ex_why_dualizing_doesnt_work}
    \sirup \cite{pruning} skips calling \SBA when modifying $R$, by constructing auxiliary sets $A = \{i \,|\, V[j,i] \neq 0, i \neq j\}$ and $B \subseteq \{j\} \cup A$ to execute specific column additions.
    This approach, for coboundary matrices, will not produce a reduced matrix.
    Indeed, let $\mathcal{K}$ be the filtered simplicial complex in \cref{fig_complex_nodual}, and 
    \[
    \begin{tikzpicture}[x=0.45cm, y=-0.38cm, font=\scriptsize, baseline=0cm]
    \Rmat{bc,ce,be,ae,cd,de,e,d,c,b,a}{11}{6}
       {9/2, 8/3, 7/4, 6/5}
       {8/0, 9/0, 6/1, 7/1, 6/2, 7/2, 8/2, 6/3, 7/3} 
    \coordinate (leftside) at (11*.45 cm,0);
    \begin{scope}[shift={(15,0)}]
    \Rmat[V]{bc,ce,be,ae,cd,de,e,d,c,b,a}{11}{6}{}
      {0/0, 1/1, 2/2, 3/3, 4/4, 5/5,
       6/6, 7/6, 8/6, 10/6, 7/7, 8/7, 10/7, 8/8, 10/8, 9/9, 10/9, 10/10}
    \coordinate (rightside) at (-1.5*.45 cm,0);
    \end{scope}
    \node[font=\normalsize] at ($(leftside)!.5!(rightside)$) {,};
    \end{tikzpicture}
    \]
    the outputs of \SBA on $\mathcal{K}$.
    If we want to remove the edge $ae$ (so $j = 3$), we get $A = \emptyset$ since \row{V}{3} is empty except for $V[3,3]=1$.
    That is, in \sirup we would skip the \texttt{for} loop and remove \row{R}{3}, \col{R}{3}, \row{V}{3}, and \col{V}{3}.
    This yields an unreduced matrix $R'$ from $R$, as
    \[
    \begin{tikzpicture}[x=0.45cm, y=-0.38cm, font=\scriptsize, baseline=0cm]
    \begin{scope}
    \fill[rm] (3,-1.2) rectangle (4,11);
    \fill[rm] (-1.5,3) rectangle (11,4);
    \fill[rmpiv] (8,3) rectangle ++(1,1);
    \Rmat{bc,ce,be,ae,cd,de,e,d,c,b,a}{11}{6}
         {9/2, 7/4, 6/5}
         {8/0, 9/0, 6/1, 7/1, 6/2, 7/2, 8/2, 6/3, 7/3, 8/3}
    \coordinate (leftside) at (11*.45 cm,0);
    \end{scope}
    \begin{scope}[shift={(16,0)}]
    \coordinate (rightside) at (-1.5*.45 cm,0);
      \Rmat[R']{bc,ce,be,cd,de,e,d,c,b,a}{10}{5}
           {7/2, 8/2, 6/3, 5/4}
           {7/0, 8/0, 5/1, 6/1, 5/2, 6/2}
    \end{scope}
    \node[font=\normalsize] at ($(leftside)!.5!(rightside)$) {$\Longrightarrow$};
    \end{tikzpicture} \; .
    \]
\end{example}

\section{Restoring \SBA}\label{restoring_SBA}

In this section, we present another algorithm to update a decomposition $R=DV$, but rather than adjusting for a removed simplex, this algorithm adjusts for modified representative cycles.

\begin{definition}\label{def_rep_cycles}
Let $D$ be the boundary matrix of a filtration $\filt$, and let 
\begin{equation}
Z(D) \coloneqq \{\, j \in \filt \ | \ \not\exists\ i \in\filt \text{ s.t. } (i,j) \text{ is a pivot pair} \,\}\; .
\end{equation}
Given a reduced decomposition $R=DV$, we have $\col{R}{j} = 0$ if and only if $j \in Z(D)$.
The \define{representative cycles} of $D$, with respect to $R$, are the columns \col{V}{j} such that $j \in Z(D)$. 
Given another decomposition $R'=DV'$ for the same $D$, we say that $R$ and $R'$ \define{produce the same representative cycles} if \col{V}{j} = \col{V'}{j} for every $j \in Z(D)$.
Similarly, we may define the representative cycles (of the \textit{finite} bars) in terms of the reduced matrix $R$ as elements of the set $\{\,\col{R}{j} \ |\ \text{low}_R(j) = i \text{ and } \col{R}{i} = 0 \,\}$.
\end{definition}

\begin{algorithm2e}[hbt!]
    \caption{\SBA Restoration (\texttt{restore})}
    \label{alg:restore}
    \KwData{Left-to-right reduced matrix $R'$, invertible operations matrix $V'$}
    \KwResult{Matrices $R$ and $V$}
    \vspace{2mm}
    $R \leftarrow R'$\;
    $V \leftarrow V'$\;
    \For{$j = 0,1, \dots, n-1$}{
        \texttt{jNeg} = bool($\col{R}{j}\neq 0$)\;
        \For{$i = n-1,n-2,\dots,1,0$}{
            \If{$i \neq j$ and $V[i,j] \neq 0$}{
                \texttt{addedZCol} = bool($\col{R}{i}=\emptyset$)\;
                \texttt{addedNKCol} = bool(\,\texttt{jNeg} $\wedge \neg$\texttt{addedZCol} $\wedge (\low{j} > \low{i}$)\,)\;
                    \If{(\texttt{addedZCol} or \texttt{addedNKCol})}{
                        \coladd{R}{i}{j}\;
                        \coladd{V}{i}{j}
                    }
                }
            }
        }
    \Return $R, V$
\end{algorithm2e}

\begin{proposition}\label{restore_gives_correct_pivots}
Let $D$ be the boundary matrix for \filt, $R'=DV'$ the decomposition of a left-to-right barcode reduction of $D$, and $R,V$ the output of \cref{alg:restore} on $R',V'$. 
Then $r(D)(i,j) = r(R)(i,j)$ for all $i,j$.
\end{proposition}


\begin{proof}
    Since $R'$ is produced by a barcode reduction, we know that $r(D)(i,j) = r(R')(i,j)$ for any $i,j$.
    It is then sufficient to show that $r(R)(i,j) = r(R')(i,j)$ for any $i,j$, which we do by showing that the column operations preserve the rolls.
    Column additions in \restore{$R',V'$} will only occur if \texttt{addedZCol} or \texttt{addedNKCol} are true.
    If \texttt{addedZCol} is true, then $\col{R}{i} = 0$, and therefore \coladd{R}{i}{j} does not change \col{R}{j}.
    If \texttt{addedNKCol} is true, then $\low{j}$ $>$ \low{$i$}.
    Therefore, both additions preserve the rolls.
\end{proof}

We characterize the decomposition produced by \SBA among all left-to-right reductions.

\begin{lemma}\label{lem:sba_criterion}
Let $D$ be an $N \times N$ matrix over $\mathbb{Z}_2$, and let $R = DV$ with $R$ reduced and $V$ invertible and upper-triangular.
Then $R, V$ are the output of \SBA$(D, V)$ if and only if, for every $i < j$ with $V[i, j] \neq 0$,
\begin{enumerate}
    \item \label{item:sba_cireterion1} $\col{R}{i} \neq 0$, and
    \item \label{item:sba_cireterion2} if $\col{R}{j} \neq 0$, then $\lowpM{R}{i} > \lowpM{R}{j}$.
\end{enumerate}
\end{lemma}

\begin{proof}
Let $(R_{\mathrm{SBA}}, V_{\mathrm{SBA}})$ be the output of \SBA$(D, V)$, and $e_j$ the $j$th standard basis vector.

\emph{($\Rightarrow$)}
We show by induction on the column index $j$ that $(R_{\mathrm{SBA}}, V_{\mathrm{SBA}})$ satisfies \ref{item:sba_cireterion1} and \ref{item:sba_cireterion2} for all $i < j$.
Once \cref{alg:SBA} finishes column $p$, neither $\col{R}{p}$ nor $\col{V}{p}$ changes again.
Suppose that while reducing column $j$, \cref{alg:SBA} adds columns $p_1, \dots, p_m < j$ in this order, and let $\ell_k \coloneqq \lowpM{R_{\mathrm{SBA}}}{p_k}$ be the lowest non-zero row of the working column $j$ right before the $k$th addition.
Because both columns have a $1$ in row $\ell_k$ and zeros below it (in rows $> \ell_k$), the $k$th addition cancels row $\ell_k$ without introducing non-zeros in rows $> \ell_k$; hence $\ell_1 > \dots > \ell_m$, with $\ell_m > \lowpM{R_{\mathrm{SBA}}}{j}$ if $\col{R_{\mathrm{SBA}}}{j} \neq 0$.
Since $\col{V_{\mathrm{SBA}}}{j} = e_j + \sum_{k=1}^m \col{V_{\mathrm{SBA}}}{p_k}$, every $i < j$ with $V_{\mathrm{SBA}}[i, j] \neq 0$ satisfies $V_{\mathrm{SBA}}[i, p_k] \neq 0$ for some $k$, so $i \leq p_k$.
If $i = p_k$, then $\col{R_{\mathrm{SBA}}}{i} \neq 0$ and $\lowpM{R_{\mathrm{SBA}}}{i} = \ell_k$; if $i < p_k$, the induction hypothesis for column $p_k$ (which has $\col{R_{\mathrm{SBA}}}{p_k} \neq 0$) gives $\col{R_{\mathrm{SBA}}}{i} \neq 0$ and $\lowpM{R_{\mathrm{SBA}}}{i} > \ell_k$.
In both cases \ref{item:sba_cireterion1} holds, and if $\col{R_{\mathrm{SBA}}}{j} \neq 0$, then $\lowpM{R_{\mathrm{SBA}}}{i} \geq \ell_k > \lowpM{R_{\mathrm{SBA}}}{j}$, proving \ref{item:sba_cireterion2}.

\emph{($\Leftarrow$)}
Since $(R_{\mathrm{SBA}}, V_{\mathrm{SBA}})$ satisfies \ref{item:sba_cireterion1} and \ref{item:sba_cireterion2} and $R = DV$, it suffices to show $V_1 = V_2$ for any two decompositions $R_1 = DV_1$ and $R_2 = DV_2$ satisfying the hypotheses and \ref{item:sba_cireterion1} and \ref{item:sba_cireterion2}.
We prove $\col{V_1}{j} = \col{V_2}{j}$ by induction on $j$; by the induction hypothesis, $\col{R_1}{p} = D\col{V_1}{p} = \col{R_2}{p}$ for all $p < j$.
For $s \in \{1, 2\}$, set
\[
T_s \coloneqq \{\, k < j \mid \col{R_s}{k} \neq 0 \text{ and, if } \col{R_s}{j} \neq 0,\ \lowpM{R_s}{k} > \lowpM{R_s}{j} \,\}.
\]
By \ref{item:sba_cireterion1} and \ref{item:sba_cireterion2}, if $k \in T_s$ and $V_s[i, k] \neq 0$ with $i < k$, then $i \in T_s$.
Since $V_s$ is unit upper-triangular, the $|T_s|$ linearly independent columns $\{\col{V_s}{k} \mid k \in T_s\}$ lie in $\operatorname{span}\{e_k \mid k \in T_s\}$, and hence form a basis of it.
By \ref{item:sba_cireterion1} and \ref{item:sba_cireterion2} for column $j$, the vector $\col{V_s}{j} + e_j$ also lies in this subspace, so $\col{V_s}{j} = e_j + \sum_{p \in P_s} \col{V_s}{p}$ for some $P_s \subseteq T_s$.
Multiplying by $D$ gives $\col{R_s}{j} = \col{D}{j} + \sum_{p \in P_s} \col{R_s}{p}$, and summing over $s \in \{1, 2\}$ yields $\col{R_1}{j} + \col{R_2}{j} = \sum_{q \in P_1 \triangle P_2} \col{R_1}{q}$.
Suppose $P_1 \triangle P_2 \neq \emptyset$.
Because $R_1$ is reduced, the columns $\col{R_1}{q}$ for $q \in P_1 \triangle P_2$ are non-zero, with pairwise distinct $\mathrm{low}$ values.
Let $q^* \in P_1 \triangle P_2$ maximize $\ell \coloneqq \lowpM{R_1}{q^*}$, so the sum has a $1$ in row $\ell$ and zeros below row $\ell$.
Assuming by symmetry that $q^* \in P_1 \subseteq T_1$, column $\col{R_1}{j}$ has zeros in row $\ell$ and below (since either $\col{R_1}{j} = 0$ or $\lowpM{R_1}{j} < \ell$).
Hence $\col{R_2}{j}$ has a $1$ in row $\ell$ and zeros below, so $\lowpM{R_2}{j} = \ell = \lowpM{R_2}{q^*}$ with $q^* < j$, contradicting that $R_2$ is reduced.
Thus $P_1 = P_2$, which gives $\col{V_1}{j} = \col{V_2}{j}$.
\end{proof}

Condition \ref{item:sba_cireterion1} rules out contributions from zeroed columns, while \ref{item:sba_cireterion2} reflects that \cref{alg:SBA} only adds columns to cancel pivots (as a result, $\lowp{j}$ strictly decreases with each addition).
The true / false boolean values \texttt{addedZCol} and \texttt{addedNKCol} in \cref{alg:restore} test precisely for violations of conditions \ref{item:sba_cireterion1} and \ref{item:sba_cireterion2}, respectively.

\begin{theorem}\label{th_ELZ_restoration_correct}
Let $D$ be a (co)boundary matrix for $\filt$, $R' = DV'$ be a left-to-right barcode reduction of $D$, $\overline{R}, \overline{V}$ be the output of \cref{alg:restore} on $R', V'$, and $R, V$ be the output of \SBA$(D, V)$.
Then $\overline{R} = R$ and $\overline{V} = V$; in particular, $\overline{R}$ and $R$ produce the same representative cycles.
\end{theorem}

\begin{proof}
Let $(\tilde{R}, \tilde{V})$ denote the matrices in \cref{alg:restore} which initialized to $(R', V')$.
Since $R' = DV'$ is a left-to-right barcode reduction, $\tilde{R}$ is reduced and $\tilde{V}$ is unit upper-triangular at initialization.
Whenever \cref{alg:restore} adds column $i$ to column $j$, we have $i \neq j$ and $\tilde{V}[i, j] \neq 0$, hence $i < j$ by upper-triangularity of $\tilde{V}$.
Applying the same left-to-right column addition to $\tilde{R}$ and $\tilde{V}$ preserves $\tilde{R} = D\tilde{V}$ and keeps $\tilde{V}$ unit upper-triangular.
Moreover, an addition occurs only when either $\col{\tilde{R}}{i} = 0$ (\texttt{addedZCol}), leaving $\col{\tilde{R}}{j}$ unchanged, or $\col{\tilde{R}}{j} \neq 0$, $\col{\tilde{R}}{i} \neq 0$, and $\lowpM{\tilde{R}}{i} < \lowpM{\tilde{R}}{j}$ (\texttt{addedNKCol}), which modifies only rows $\leq \lowpM{\tilde{R}}{i} < \lowpM{\tilde{R}}{j}$ and thus preserves $\col{\tilde{R}}{j} \neq 0$ and $\lowpM{\tilde{R}}{j}$.
Throughout execution, every column $k$ is zero if and only if the same column is zero in $R'$, and both columns have the same index $\lowp{k}$.
In particular, $\tilde{R}$ remains reduced.

In the outer for-loop, entries $i > j$ satisfy $\tilde{V}[i, j] = 0$ and $i = j$ is skipped.
As $i$ steps down from $j - 1$ to $0$, since $\tilde{R}$ is reduced (so $\lowpM{\tilde{R}}{i} \neq \lowpM{\tilde{R}}{j}$ when both columns are non-zero), \texttt{addedZCol} or \texttt{addedNKCol} holds if and only if $(i, j)$ violates conditions \ref{item:sba_cireterion1} or \ref{item:sba_cireterion2} of Lemma~\ref{lem:sba_criterion}.
When $\tilde{V}[i, j] = 1$ and a violation occurs, adding $\col{\tilde{V}}{i}$ to $\col{\tilde{V}}{j}$ sets $\tilde{V}[i, j] \leftarrow 1 + \tilde{V}[i, i] = 0$, leaving $\tilde{V}[k, j]$ unchanged for all $k > i$ (since $\tilde{V}[k, i] = 0$).
No previously checked entry $\tilde{V}[k, j]$ ($k > i$) is disturbed, so when the inner loop finishes, column $j$ satisfies conditions \ref{item:sba_cireterion1} and \ref{item:sba_cireterion2}, and is never modified again.
Hence $(\overline{R}, \overline{V})$ satisfies Lemma~\ref{lem:sba_criterion}, giving $(\overline{R}, \overline{V}) = (R, V)$.
\end{proof}

\begin{remark}\label{rmk:parallel_restore}
Since the columns $(\col{R'}{i}, \col{V'}{i})$ are zero if and only if the corresponding columns  $(\col{\tilde{R}}{i}, \col{\tilde{V}}{i})$ are zero, and the corresponding pairs have the same index $\lowp{i}$, replacing $\col{R}{i}$ and $\col{V}{i}$ on the right-hand side of the additions in \cref{alg:restore} with $\col{R'}{i}$ and $\col{V'}{i}$ yields the same output $(R, V)$ while allowing every column $j$ (or any subset of columns) to be restored independently in parallel.
\end{remark}

\begin{figure}[h]
\centering
\begin{minipage}{0.34\textwidth}
\centering
\begin{tikzpicture}[scale=0.6, every node/.style={font=\small}]
  \coordinate (a) at (2,3);
  \coordinate (b) at (0,1.5);
  \coordinate (c) at (4,1.5);
  \coordinate (d) at (2,0);
  \draw[thick] (a)--(b)--(d)--(c)--(a) (b)--(c);
  \foreach \v/\pos in {a/above, b/left, c/right, d/below}
    \fill (\v) circle (2.5pt) node[\pos] {$\v$};
\end{tikzpicture}
\end{minipage}%
\hfill
\begin{minipage}{0.62\textwidth}
\centering
\begin{tikzpicture}[x=0.55cm, y=-0.42cm, font=\footnotesize]
  \Rmat[D]{a,b,c,d,ab,bc,ac,cd,bd}{9}{4}{}
       {4/0, 4/1, 5/1, 5/2, 6/0, 6/2, 7/2, 7/3, 8/1, 8/3}
\end{tikzpicture}
\end{minipage}
\caption{Filtered simplicial complex (left) and its coboundary matrix (right), for \cref{ex_lefttoright_necessary_restoring}.}
\label{fig_ELZ_no_right_simplex}
\end{figure}

\begin{example}\label{ex_lefttoright_necessary_restoring}
The assumption on left-to-right barcode reductions we made in \cref{th_ELZ_restoration_correct} is necessary.
Indeed, consider the simplicial complex $\mathcal{K}$ from \cref{fig_ELZ_no_right_simplex} (left), for which \SBA computes a decomposition $R=DV$ as
\[
\begin{tikzpicture}[x=0.345cm, y=-0.38cm, font=\scriptsize, baseline=0cm]
  \RD
  \begin{scope}[shift={(24.6,0)}]
    \Rmat[V]{a,b,c,d,ab,bc,ac,cd,bd}{9}{4}{}
      {0/0, 1/1, 2/2, 3/3, 4/4, 5/5, 6/4, 6/5, 6/6, 7/7, 8/5, 8/7, 8/8}
  \end{scope}
\end{tikzpicture} \; .
\]
Suppose we then perform \coladd{R}{8}{6}, which is a right-to-left addition respecting the rolls, then \coladd{R}{6}{8}, producing
\[
\begin{tikzpicture}[x=0.345cm, y=-0.38cm, font=\scriptsize, baseline=0cm]
  \RD
  \begin{scope}[shift={(24.6,0)}]
    \foreach \c/\r in {6/7, 6/8} \fill[gry] (\c,\r) rectangle ++(1,1);
    \Rmat[V]{a,b,c,d,ab,bc,ac,cd,bd}{9}{4}{}
      {0/0, 1/1, 2/2, 3/3, 4/4, 5/5, 6/4, 6/6, 6/7, 6/8, 7/7, 8/4, 8/5, 8/6}
  \end{scope}
\end{tikzpicture}\; .
\]
Using this as input to \restore{$R,V$}, we compute
\[
\begin{tikzpicture}[x=0.345cm, y=-0.38cm, font=\scriptsize, baseline=0cm]
  \RD
  \begin{scope}[shift={(24.6,0)}]
    \foreach \c/\r in {6/7, 6/8} \fill[gry] (\c,\r) rectangle ++(1,1);
    \Rmat[V]{a,b,c,d,ab,bc,ac,cd,bd}{9}{4}{}
      {0/0, 1/1, 2/2, 3/3, 4/4, 5/5, 6/5, 6/7, 6/8, 7/7, 8/4, 8/6, 8/7, 8/8}
  \end{scope}
\end{tikzpicture}\; .
\]
The representative cycles are not restored properly, as the output of \SBA always produces a unit-upper triangular operations matrix $V$.
\end{example}

\section{Experiments}
\label{sec:experiments}

In this section, we present several experiments to test the efficiency of \cref{alg:CoF-SiRUP} and \cref{alg:restore}. 
All computations were performed on a 2020 MacBook Pro with an Apple M1 chip and 16~GB of RAM.
All programs are single-threaded and were compiled with Apple clang: the program containing \phat, \cosirup and the restoration experiments with \texttt{-O2 -std=c++17}, \ripser with \texttt{-O3 -DNDEBUG}, and \phat-\sirup with \texttt{-O3 -std=c++20 -DNDEBUG}.
The code for running the experiments is available in anonymized format at \cite{cofsirup_github_repo}.
In each experiment, we start with a data set and form the coboundary matrix $D$.

\subsection{\cosirup experiments}
\label{sec:cosirup_experiments}

The experiment results displayed in \Cref{tab_sirup_redo} perform computations in the following diagram:
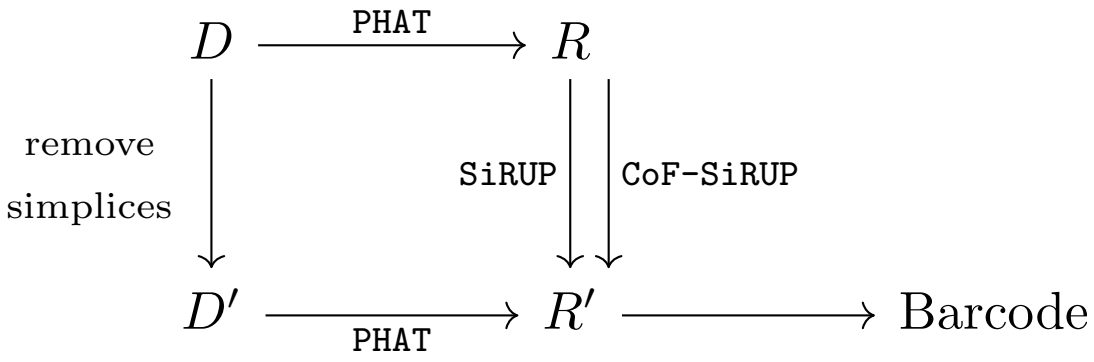
\[\begin{tikzcd}
	D && R && \\
	\\
	{D'} && {R'} && {\text{Barcode}}
	\arrow["{\phat}", from=1-1, to=1-3]
	\arrow["\begin{array}{c} \text{remove} \\ \text{simplices} \end{array}"', from=1-1, to=3-1]
	\arrow["{\sirup}"', from=1-3, to=3-3]
	\arrow["{\cosirup}", shift left=3, from=1-3, to=3-3]
	\arrow["{\phat}"', from=3-1, to=3-3]
	\arrow[from=3-3, to=3-5]
\end{tikzcd}\]
\noindent
We verified in the experiments that the diagram commutes, then tested how long each route takes for the computation.
This is a replication of the experiments listed in the update files from \cite{pruning} (number of simplices in brackets), adding \cosirup.
\phat and \sirup are the faster of their variants, and their times coincide with the ones from \cite{pruning}.
When considering only the computation time, \cosirup takes at most 0.07~ms on every dataset. 
The last four columns in \cref{tab_sirup_redo} also consider the loading (reading) time. 
\phat parses the smaller matrix file, \sirup loads $R$ and $V$, and \cosirup loads $R$ either from text (the format \phat and \sirup read) or from a binary file.
Once loading is accounted for, the picture changes: reading the stored matrices as text now makes up almost all of the time of \sirup and of \cosirup (text), \sirup is slower than the best \phat variant on all datasets, and \cosirup with text input is only marginally faster than \phat (between 1.1 and 1.4 times faster). 
On the other hand, with the binary format, \cosirup is the fastest method by a factor between 13 and 26 over \phat.
In \cref{apx:growing_removed} we examine the the performance of \cosirup when a growing number of simplices is removed.

\begin{table}[htbp]
\caption{Replication of experiments in \cite{pruning} with added \cosirup, without and with loading the input (ms). Best performance in each case is in bold.\\}
\label{tab_sirup_redo}
\centering
\setlength{\tabcolsep}{4pt}
\begin{tabular}{lrrrrrrr}
\toprule
 & \multicolumn{3}{c}{Compute only} & \multicolumn{4}{c}{Compute + loading} \\
\cmidrule(lr){2-4}\cmidrule(lr){5-8}
Dataset (\# removed) & \phat & \sirup & \cosirup & \phat & \sirup & CoF-text & CoF-bin \\
\midrule
alpha\_cube (5) & 16.5 & 5.88 & \textbf{0.0199} & 227 & 350 & 214 & \textbf{16.9} \\
vr\_dsphere (183) & 687 & 1,110 & \textbf{0.0563} & 5,110 & 9,320 & 3,560 & \textbf{244} \\
vr\_senate (20) & 311 & 1,390 & \textbf{0.0628} & 4,940 & 9,400 & 3,890 & \textbf{187} \\
\bottomrule
\end{tabular}
\end{table}

One of the motivations behind \cosirup is to have a method that works in cohomology, which is often an advantage for Vietoris--Rips and \v{C}ech filtration, so we include a comparison with \ripser \cite{bauer2021ripser}. 
However, software like \ripser does not have a simple option to remove a random simplex, so to perform a fair comparison, we remove $n$ random vertices together with all simplices containing them. 
The resulting averaged (over 5 random samples) running times are displayed in \cref{tab_compare_ripser}
(the average number of removed simplices is in brackets).
These experiments compute the following diagram:
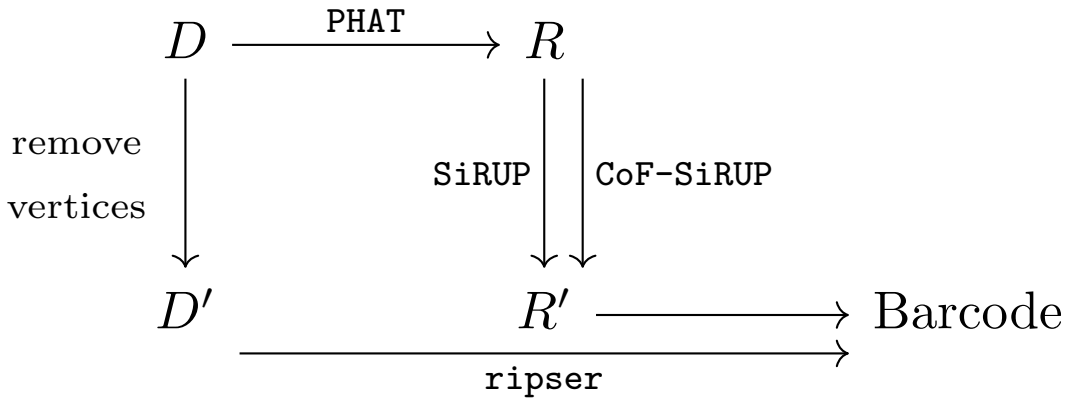
\[\begin{tikzcd}
	D && R && \\
	\\
	{D'} && {R'} && {\text{Barcode}}
	\arrow["{\phat}", from=1-1, to=1-3]
	\arrow["\begin{array}{c} \text{remove} \\ \text{vertices} \end{array}"', from=1-1, to=3-1]
	\arrow["{\sirup}"', from=1-3, to=3-3]
	\arrow["{\cosirup}", shift left=3, from=1-3, to=3-3]
	\arrow["{\ripser}"', shift right=3, from=3-1, to=3-5]
	\arrow[from=3-3, to=3-5]
\end{tikzcd}\]
In \cref{tab_compare_ripser}, every reported time includes loading and reading the barcode, and \ripser and \phat recompute from the remaining points.
Only selected values of $n$ are shown. ``--'' means that \sirup exceeded the timeout limit of 100 seconds. 
On vr\_dsphere, \cosirup with binary input is faster than \ripser up to $n=50$; \sirup exceeded its time limit for $n=50$ and larger $n$. 
On vr\_torus, \cosirup with binary input is faster than \ripser up to $n=100$; \sirup exceeded the timeout limit for $n=100$ and larger $n$. 
For larger $n$, since a significant portion of the complex is removed, recomputing the remaining from scratch is cheaper than updating the stored matrix, as expected. 
vr\_dsphere has 139,328 simplices in total, from 230 points, and vr\_torus has 120,698, from 400 points.
With text input, \cosirup is slower than \ripser, because reading the stored matrix as text takes longer than recomputing, but in binary format \cosirup is faster until, as expected, too big a portion of the filtration is removed.

\begin{table}[htbp]
\caption{Average running times and number (\#) of removed simplices when $n$ vertices are removed from two datasets, for \ripser, \sirup, and \cosirup, in ms, including loading time (from text and binary file for \cosirup). Average is over 5 random selections of vertices, with all their cofaces removed. Best time in each case is in bold.\\}
\label{tab_compare_ripser}
\centering
\setlength{\tabcolsep}{2.5pt}
\begin{tabular}{rrrrrrrrrrr}
\toprule
 & \multicolumn{5}{c}{vr\_dsphere} & \multicolumn{5}{c}{vr\_torus} \\
\cmidrule(lr){2-6}\cmidrule(lr){7-11}
$n$ & \# & \ripser & \sirup & CoF-text & CoF-bin & \# & \ripser  & \sirup & CoF-text & CoF-bin \\
\midrule
1   & 1,864   & 44.1 & 2,452 & 105 & \textbf{7.74} & 1,208 & 33.6 & 984 & 87.8 & \textbf{6.00} \\
5   & 14,487  & 40.9 & 21,726 & 109 & \textbf{12.6} & 6,606 & 32.1 & 6,092 & 88.5 & \textbf{6.79} \\
20  & 49,646  & 32.7 & -- & 119 & \textbf{22.3} & 21,555 & 29.2 & 21,142 & 89.4 & \textbf{8.81} \\
50  & 96,306  & 19.6 & -- & 115 & \textbf{17.6} & 54,573 & 22.5 & 78,022 & 93.4 & \textbf{13.1} \\
100 & 128,276 & \textbf{8.14} & -- & 108 & 11.0 & 85,608 & 14.1& -- & 91.6 & \textbf{10.8} \\
200 & 139,190 & \textbf{3.20} & -- & 105 & 8.59 & 113,424 & \textbf{5.79} & -- & 89.1 & 8.35 \\
\bottomrule
\end{tabular}
\end{table}

The previous experiments using Vietoris-Rips have a top dimension of 4 with a cutoff radius.
When there is no top dimension, removing certain ``bad vertices'' can cause slower updates.
We highlight this issue in the Appendix \ref{apx:cof_dense}.

\subsection{Restoring \SBA experiments}

We test the restoration algorithm (Algorithm~\ref{alg:restore}) on the boundary matrix and on the coboundary matrix of two Vietoris--Rips complexes, vr\_dsphere (65,825 simplices) and vr\_torus (65,698 simplices), both of dimension at most four, taken from \cite{pruning} but generated originally using \cite{tadasets}. 
Each matrix is first reduced with either the exhaustive or the random l-t-r reduction procedure while keeping $V$, so that $R=DV$. 
\cref{alg:restore} is then applied to the result. 
We compare the representative cycles with those of the standard barcode algorithm (SBA) run from scratch on the same matrix.
Only the restoration is timed (median of five repetitions), the reduction and the comparison are not.

The \define{exhaustive} algorithm \cite{Edel-Olsb,linkingnumbers,CZ05} is almost identical to \cref{alg:SBA} but it also adds a column $j$, once its pivot is found, to all columns $j'$ that have a non-zero element in row $\lowp{j}$, thus \emph{exhausting} the row.
\define{Random l-t-r} is a random left-to-right reduction: before each step of the normal reduction of a column, with probability $q$ one extra left-to-right addition is made (at most three per column, using an earlier column that is zero or whose pivot lies below the current pivot, and that has at most 64 entries in $V$). 
The case $q=0$ recovers \SBA. 
Each value of $q$ is run with 5 random seeds, and we present the average computing time.

In these experiments, there are no previous methods against which to test the method. 
Therefore, we simply reduced some inputs using left-to-right barcode algorithms that are not \SBA, and then applied \cref{alg:restore} to them, timing the computation.

\begin{table}[htbp]\centering
\setlength{\tabcolsep}{4pt}
\caption{Time of the restoration in ms, averaged over the runs for the random l-t-r. The ``Exhaustive'' and ``Random l-t-r'' columns are the times it took our algorithm to restore \SBA from the corresponding reduction. The last column represents the original reduction, i.e., without running the restoration.\\}
\label{tab_restoring_time}
\begin{tabular}{llrrrrr}
\toprule
\multirow{2}{*}{Dataset} & \multirow{2}{*}{Matrix} & \multirow{2}{*}{Exhaustive} & \multicolumn{3}{c}{Random l-t-r} & \multirow{2}{*}{SBA from scratch} \\
\cmidrule(lr){4-6}
 & & & $q=0$ & $q=0.5$ & $q=1$ & \\
\midrule
vr\_dsphere & boundary   & 24.5 & 6.76 & 437 & 871   & 62.7 \\
            & coboundary & 58.5 & 4.91 & 605 & 1,770 & 121 \\
vr\_torus   & boundary   & 9.56 & 4.06 & 397 & 879   & 30.1 \\
            & coboundary & 20.0 & 3.00 & 271 & 1,310 & 53.4 \\
\bottomrule
\end{tabular}
\end{table}


We remark that there is a significant number of operations to be performed: for exhaustive on the boundary matrix of vr\_dsphere only 7,473 of the 22,127 death cycles agree with \SBA before it is applied and thus needs updating.
For the exhaustive algorithm, the restoration is 2 to 3 times faster than running \SBA from scratch. 
With $q=0$ nothing has to be undone, and the time (3.0--6.8~ms) is only the scan of $V$.
For $q>0$ the restoration is 5 to 29 times slower than recomputing: these random reductions are deliberately wasteful and leave $V$ with 6 to 31 times as many nonzero entries as \SBA, and the restoration has to undo all of that. 
Its cost therefore follows the amount of extra work the reduction did, and it pays off when the reduction did a moderate amount, as exhaustive does.

We also experimented on two algorithms that use right-to-left column additions, and show that after applying \cref{alg:restore} they do not always produce the proper representative cycles.
These can be seen in \cref{apx:rlt}.

\bibliography{references}

@book{Dey_Wang_2022, 
    place={Cambridge}, 
    title={Computational Topology for Data Analysis}, 
    publisher={Cambridge University Press}, 
    author={Dey, Tamal Krishna and Wang, Yusu}, 
    year={2022}
}

@Article{pruning,
author = {Barbara Giunti and Jānis Lazovskis},
title = {Pruning vineyards: Updating barcodes and representative cycles by removing simplices},
journal = {Foundations of Data Science},
pages = {},
year = {2026},
issn = {},
}

@misc{dey2022updating,
	title={Updating Barcodes and Representatives for Zigzag Persistence}, 
	author={Tamal K. Dey and Tao Hou},
	year={2022},
	note={Preprint available at arXiv:2112.02352},
}

@article{luo2023accelerating,
title = {Accelerating iterated persistent homology computations with warm starts},
journal = {Computational Geometry},
volume = {120},
pages = {102089},
year = {2024},
author = {Yuan Luo and Bradley J. Nelson},
}

@inproceedings{vines_and_vineyards,
	author = {Cohen-Steiner, David and Edelsbrunner, Herbert and Morozov, Dmitriy},
	title = {Vines and Vineyards by Updating Persistence in Linear Time},
	year = {2006},
	publisher = {Association for Computing Machinery},
	address = {New York, NY, USA},
	booktitle = {Proceedings of the Twenty-Second Annual Symposium on Computational Geometry},
	pages = {119–126},
}

@misc{DONUT,
  author = {Giunti, Barbara and Lazovskis, J{\=a}nis and Rieck, Bastian},
  title = {{DONUT}: {D}atabase of {O}riginal \& {N}on-{T}heoretical {U}ses of {T}opology},
  note = {\url{https://donut.topology.rocks}},
  year = {2022},
  key = {DONUT}
}

@book{hatcher2002algebraic,
  title={Algebraic topology},
  author={Hatcher, Allen},
  year={2002},
  publisher={Cambridge University Press}
}

@article{ELZ2002,
  author  = {Edelsbrunner, Herbert and Letscher, David and Zomorodian, Afra},
  title   = {Topological Persistence and Simplification},
  journal = {Discrete \& Computational Geometry},
  volume  = {28},
  number  = {4},
  year    = {2002},
  pages   = {511--533},
  doi     = {10.1007/s00454-002-2885-2}
}

@article{keepingitsparse,
  author        = {Bauer, Ulrich and Masood, Talha Bin and Giunti, Barbara and Houry, Guillaume and Kerber, Michael and Rathod, Abhishek},
  title         = {Keeping it sparse: {C}omputing persistent homology revisited},
  journal       = {Computing in Geometry and Topology},
  volume        = {3},
  number        = {1},
  pages         = {6:1--6:26},
  year          = {2024},
  doi           = {10.57717/cgt.v3i1.50},
}

@Article{big_steps,
author={Nigmetov, Arnur and Morozov, Dmitriy},
title={Topological Optimization with Big Steps},
journal={Discrete {\&} Computational Geometry},
year={2024},
month={Jul},
day={01},
volume={72},
number={1},
pages={310-344},
issn={1432-0444},
doi={10.1007/s00454-023-00613-x},
}

@misc{cofsirup_github_repo,
	author = {Anonymous},
	title = {{Anonymized GitHub repository with code for the experiments of ``Updating cohomology after removal and restoring
representative cycles"}},
	year = {2026},
	type = {Software},
	publisher = {Github},
	url = {https://anonymous.4open.science/r/CoF-SiRUP-43D3/},
}

@article{bauer2021ripser,
	title={Ripser: efficient computation of {V}ietoris--{R}ips persistence barcodes},
	author={Bauer, Ulrich},
	journal={Journal of Applied and Computational Topology},
	pages={1--33},
	year={2021},
	volume={5},
 	number={3},
	publisher={Springer}
}

@article{CZ05,
author={Zomorodian, A. and  Carlsson, G.},
title={Computing Persistent Homology},
journal={Discrete {\&} Computational Geometry},
volume={33}, 
pages={249–274},
year={2005},
}

@article{linkingnumbers,
author = {Edelsbrunner, Herbert and Zomorodian, Afra},
journal = {Homology, Homotopy and Applications},
number = {2},
pages = {19-37},
publisher = {International Press, Somerville},
title = {Computing linking numbers of a filtration},
volume = {5},
year = {2003},
}

@Article{Edel-Olsb,
	author={Edelsbrunner, Herbert
	and {\"O}lsb{\"o}ck, Katharina},
	title={Tri-partitions and Bases of an Ordered Complex},
	journal={Discrete {\&} Computational Geometry},
	year={2020},
	day={01},
	volume={64},
	number={3},
	pages={759-775},
	issn={1432-0444},
}

@misc{tadasets,
	title = {{TaDAset - a Scikit-TDA project}},
  author = {Nathaniel Saul and Chris Tralie},
	year = {2018},
	publisher = {GitHub},
	journal = {GitHub repository},
	howpublished = {\url{https://github.com/scikit-tda/tadasets}},
	key = {Tadaset},
	doi = {10.5281/zenodo.2533369},
}

@software{oineus,
  author  = {Nigmetov, Arnur},
  title   = {Oineus: A Library for Computing Persistent Homology},
  version = {0.9.39},
  date    = {2026-10-03},
  year    = {2026},
  url     = {https://github.com/anigmetov/oineus},
  note    = {Documentation: \url{https://oineus.readthedocs.io}},
}

\appendix
\section{Appendix}

Here we provide supporting experimental results of our work.

\subsection{Removals of top-dimensional simplices}
\label{apx:growing_removed}
We tested the performance of \cosirup when a growing number of maximal simplices is removed (in contrast with \cref{sec:cosirup_experiments}, where a growing number of vertices was removed). 
This experiment is computationally less intensive and reflects a small change in a large object. 
To be able to remove maximal simplices in a VR filtration, we truncated it using a cutoff radius.

\Cref{tab:sweep} shows the average computing time when removing $k$ random top-dimensional simplices (compute only), for $k$ from 1 to 10,000. 
The average is taken over 3 random samples. 
\cosirup is the most efficient by a large margin, staying below 0.33~ms even for 10,000 removed simplices.
\sirup is faster than \phat for the first few removals, but it soon becomes slower. 
On both datasets, \sirup is faster up to $k=10$ and slower from $k=30$ on. 
In total, vr\_dsphere has 139,328 simplices (76,718 of them of dimension four, the top dimension) and vr\_torus has 120,698 simplices (65,992 of dimension four).

\begin{table}[htbp]
\caption{Compute only, in ms. \phat recomputes from scratch; \sirup and \cosirup update the stored reduced matrix.\\}
\label{tab:sweep}
\centering\setlength{\tabcolsep}{2pt}%
\def\resultsfs{\fontsize{7}{7.2}\selectfont}
\begin{tabular}{lrrrrrrrrr}
\toprule
$k$ & 1 & 3 & 10 & 30 & 100 & 300 & 1k & 3k & 10k \\
\midrule
\multicolumn{10}{l}{vr\_dsphere} \\
\phat & 13.6 & 13.5 & 13.5 & 13.6 & 13.9 & 13.7 & 13.5 & 14.0 & 13.5 \\
\sirup & 1.61 & 5.18 & 12.4 & 31.8 & 114 & 341 & 1,150 & 3,610 & 14,700 \\
\cosirup & \textbf{0.00103} & \textbf{0.000569} & \textbf{0.00179} & \textbf{0.00165} & \textbf{0.00481} & \textbf{0.00846} & \textbf{0.0257} & \textbf{0.0756} & \textbf{0.315} \\
\midrule
\multicolumn{10}{l}{vr\_torus} \\
\phat & 11.0 & 10.9 & 11.1 & 10.8 & 11.0 & 10.9 & 11.1 & 10.9 & 10.9 \\
\sirup & 1.52 & 2.94 & 9.61 & 28.6 & 94.9 & 270 & 908 & 2,820 & 10,800 \\
\cosirup & \textbf{0.000722} & \textbf{0.00135} & \textbf{0.00139} & \textbf{0.00236} & \textbf{0.00310} & \textbf{0.00813} & \textbf{0.0196} & \textbf{0.0575} & \textbf{0.227} \\
\bottomrule
\end{tabular}
\end{table}

\subsection{Removals in dense complexes and of bad vertices}\label{apx:cof_dense}

In the previous section, we use Vietoris--Rips complexes with a cutoff radius, which are sparse. We now test \cosirup on the opposite extreme: the complete $2$-skeleton of the Vietoris--Rips complex with no cutoff, computing $H_0$ and $H_1$.
The point clouds are noisy circles with $n=200$ points (1,333,500 simplices) and $n=500$ points (20,833,750 simplices).
We remove $k$ random vertices together with all simplices containing them, and compare \cosirup with the standard barcode algorithm (\phat, on the coboundary matrix, without clearing), with \Oineus~\cite{oineus} (cohomology with clearing, one thread) and with \ripser.
\phat, \Oineus and \ripser all recompute from scratch the full filtration over the remaining points. 
\cosirup starts from the stored reduced matrix; its time includes extracting the barcode. Loading times are not included. 
\cosirup uses here an additional optimization trick, namely the cached column addition: while a repair chain adds columns into one column, that column is kept in a bit tree and written back once, so an addition costs about as much as the column that is added.
All methods returned the same barcode in every run.

\Cref{tab:dense_k} shows the average over 5 random choices of vertices.
On dense complexes, \cosirup is faster than \phat and \Oineus for every chosen $k$, and faster than \ripser for $k\le 2$.
For $n=200$, it is faster than \Oineus by a factor of 35 for $k=1$ and 1.3 for $k=25$; for $n=500$, by a factor of 25 for $k=1$ and 2.7 for $k=25$.
\ripser, which does not store anything, is the fastest method for $k\ge 5$.

\begin{table}[htbp]
\caption{Removing $k$ random vertices from the complete $2$-skeleton of a Vietoris--Rips complex (no cutoff), time to the barcode in ms, averaged over 5 random draws; \# is the average number of removed simplices. Best time in each row is in bold.\\}
\label{tab:dense_k}
\centering
\setlength{\tabcolsep}{4pt}
\begin{tabular}{rrrrrrr}
\toprule
$n$ & $k$ & \# & \ripser & \phat & \Oineus & \cosirup \\
\midrule
200 & 1 & 19,901 & 12.7 & 545 & 92.7 & \textbf{2.66} \\
 & 2 & 39,603 & 12.2 & 532 & 92.0 & \textbf{10.6} \\
 & 5 & 97,525 & \textbf{11.7} & 502 & 87.4 & 17.3 \\
 & 10 & 190,175 & \textbf{10.6} & 429 & 80.3 & 23.8 \\
 & 25 & 440,125 & \textbf{9.07} & 311 & 64.4 & 48.9 \\
\midrule
500 & 1 & 124,751 & 155 & 13,300 & 2,230 & \textbf{88.5} \\
 & 2 & 249,003 & 163 & 13,200 & 2,180 & \textbf{146} \\
 & 5 & 618,775 & \textbf{150} & 12,900 & 2,180 & 247 \\
 & 10 & 1,225,175 & \textbf{133} & 12,100 & 2,190 & 271 \\
 & 25 & 2,971,375 & \textbf{106} & 10,400 & 1,940 & 713 \\
\bottomrule
\end{tabular}
\end{table}

The average in \cref{tab:dense_k} hides large differences between vertices.
For $n=200$, we removed each of the 200 vertices on its own (\cref{tab:dense_deg}) and grouped them by their degree in the minimum spanning tree of the point cloud.
A leaf of the tree (53 vertices) is removed in 1.19~ms (median), faster than \ripser and about 78 times faster than \Oineus.
A vertex that is not a leaf (147 vertices) takes 4.2 to 9.0~ms (median per degree), up to 16.3~ms for the slowest vertex.
All of them take less than 0.1~s, but we note that the cost of an update is almost entirely the cost of its longest single repair chain. 
Removing several vertices adds up: the time for $k$ vertices grows with $k$, whereas the time of \ripser's time decreases as there are fewer simplices, which is why \ripser is the fastest from $k=5$ on.

\begin{table}[htbp]
\caption{Removing a single vertex from the complete $2$-skeleton of 200 points ($1{,}333{,}500$ simplices), grouped by the degree of the vertex in the minimum spanning tree. Time to the barcode in ms. \# is the number of vertices; \phat, \Oineus and \ripser are means, as the range is stable with respect to the vertex.\\}
\label{tab:dense_deg}
\centering
\setlength{\tabcolsep}{4pt}
\begin{tabular}{rrrrrrrr}
\toprule
Degree & \# & \multicolumn{3}{c}{\cosirup} & \phat & \Oineus & \ripser \\
\cmidrule(lr){3-5}
 & & median & mean & max & & & \\
\midrule
1 (leaf) & 53 & \textbf{1.19} & 1.25 & 2.12 & 540 & 93.1 & 12.2 \\
2 & 100 & \textbf{4.19} & 4.29 & 7.96 & 540 & 93.1 & 12.2 \\
3 & 43 & \textbf{5.26} & 5.24 & 11.9 & 540 & 93.1 & 12.2 \\
4 & 4 & \textbf{9.02} & 9.44 & 16.3 & 540 & 93.1 & 12.2 \\
\midrule
all & 200 & -- & 3.79 & 16.3 & 540 & 93.1 & 12.2 \\
\bottomrule
\end{tabular}
\end{table}

For an arbitrary vertex of degree 2, of the 19,901 removed simplices, only one removed 2-simplex changes the reduced matrix in an expensive way: the pivot of a column is lost and the repair performs a chain of 4,973 column additions, all into the same column.
That column has between 160,000 and 214,000 entries (the mean length of a nonzero column of the reduced matrix is only 208, but a few columns are extremely long, the longest having 101,992 entries before the update).
With the plain addition, an addition costs about as much as the length of this column, since two sorted lists of row indices are merged (0.5~ms total, or 3.5~ns per entry), even if the column that is added has only 198 entries. The total is the length of the chain times the length of the column; with the cached column addition, an addition costs about as much as the column that is added.
Over the 200 vertices, the longest chain has about 200 additions at the 10th percentile, about 3,000 at the median and about 8,800 at the 90th percentile (maximum 9,233).
The removed 2-simplices that start the long chains are early in the filtration (for 80\% of them the filtration value is between 0.07 and 0.22, whereas the median of all removed 2-simplices whose removal changes a pivot is 1.7).
In 138 of the 203 expensive repairs ($\ge 50$ additions), both edges of the removed 2-simplex at the vertex $v$ are edges of the minimum spanning tree, that is, $v$ lies on a path of the tree between the other two vertices of the 2-simplex.
Note that this cannot happen at a leaf, which has a single tree edge, and only 4 of the 53 leaves have a repair of more than 50 additions (at most 650 additions).

We note that the cost of removing a vertex depends strongly on the density of the complex.
To see this, we keep the same 200 points and keep only the shortest edges (and the 2-simplices whose three 1-simplices are kept).
\Cref{tab:dense_thr} shows the median time over 24 random single vertices.
\cosirup is faster than both \phat and \Oineus for every density in \cref{tab:dense_thr}, by a factor of 34 over \Oineus when each edge lies in 14 2-simplices and by a factor of 22 at 198 2-simplices per 1-simplex (the complete complex).
At the same time, the number of column additions per removed vertex grows from about 30 to about 3,800, and the longest column of the reduced matrix grows from 143 to 101,992 entries.
In the experiments with a cutoff above, an edge lies in 10 to 22 2-simplices on average, which is the sparse regime of \cref{tab:dense_thr}.
There, removing $n$ vertices stays faster than \ripser up to a large $n$: for the sphere of dimension 3 up to $n=50$, and for dimension 5 up to $n=100$ (compare $n=50$ for dimension 4 in \cref{tab_compare_ripser}).

\begin{table}[htbp]
\caption{Same 200 points, only the shortest edges kept (and the triangles whose three edges are kept); single vertex removed. Median time to the barcode in ms over 24 random vertices. Best time in each row is in bold.}\label{tab:dense_thr}
\centering
\setlength{\tabcolsep}{4pt}
\begin{tabular}{rrrrrr}
\toprule
Edges kept & Simplices & Triangles per edge & \phat & \Oineus & \cosirup \\
\midrule
10\% & 11,558 & 14 & 1.95 & 0.940 & \textbf{0.0280} \\
25\% & 67,728 & 38 & 13.2 & 5.51 & \textbf{0.110} \\
50\% & 260,752 & 76 & 62.7 & 19.9 & \textbf{0.520} \\
75\% & 675,964 & 133 & 210 & 50.6 & \textbf{1.78} \\
100\% & 1,333,500 & 198 & 533 & 92.6 & \textbf{4.12} \\
\bottomrule
\end{tabular}
\end{table}

\cosirup is fast when the complex is sparse and few simplices are removed, and when the removed vertices are leaves of the minimum spanning tree.
On the complete Vietoris--Rips complex a single non-leaf vertex takes a few milliseconds, because removing one early triangle forces a long chain of additions into very long columns, and for $k\ge 5$ recomputing with \ripser is faster.

\subsection{Restoration after right-to-left reductions}
\label{apx:rlt}

We perform more tests for \cref{alg:restore}, this time also adding two non-left-to-right algorithms to check how much the method fails on them.
\define{Swap} and \define{retrospective} \cite{keepingitsparse} are reduction procedures without clearing and compression, both using right-to-left operations, so $V$ is no longer upper triangular.
A restoration \define{fails} if its representative cycles are not the same as those of the \SBA.

\begin{table}[htbp]\centering
\caption{Time of the restoration in ms (mean over the runs; $^\dagger$ the result is not correct, see \Cref{tab:rs_cycles}). The last row is \SBA from scratch, with $V$.\\}
\label{tab:rs_time}
\begin{tabular}{lrrrr}
\toprule & \multicolumn{2}{c}{rs\_dsphere} & \multicolumn{2}{c}{rs\_torus} \\
\cmidrule(lr){2-3}\cmidrule(lr){4-5}
Algorithm & boundary & coboundary & boundary & coboundary \\ \midrule
Random, $q=0$ & 6.76 & 4.91 & 4.06 & 3.00 \\
Random, $q=0.5$ & 437 & 605 & 397 & 271 \\
Random, $q=1$ & 871 & 1,770 & 879 & 1,310 \\
Exhaustive & 24.5 & 58.5 & 9.56 & 20.0 \\
Swap$^\dagger$ & 9.20 & 60.1 & 4.28 & 17.6 \\
Retrospective$^\dagger$ & 36.1 & 119 & 10.9 & 21.0 \\
\midrule
\SBA from scratch & 62.7 & 121 & 30.1 & 53.4 \\
\bottomrule
\end{tabular}
\end{table}

\begin{table}[htbp]\centering
\caption{Representative cycles that differ from \SBA after the restoration (mean over the runs). Rows without $^\dagger$: all runs gave 0. The complexes have 22,127 (rs\_dsphere) and 22,351 (rs\_torus) death cycles.\\}
\label{tab:rs_cycles}
\begin{tabular}{lrrrr}
\toprule & \multicolumn{2}{c}{rs\_dsphere} & \multicolumn{2}{c}{rs\_torus} \\
\cmidrule(lr){2-3}\cmidrule(lr){4-5}
Algorithm & boundary & coboundary & boundary & coboundary \\ \midrule
Exhaustive & 0 & 0 & 0 & 0 \\
Random, $q=0$ & 0 & 0 & 0 & 0 \\
Random, $q=0.5$ & 0 & 0 & 0 & 0 \\
Random, $q=1$ & 0 & 0 & 0 & 0 \\
Swap$^\dagger$ & 20 & 543 & 1 & 114 \\
Retrospective$^\dagger$ & 1,089 & 690 & 274 & 80 \\
\bottomrule
\end{tabular}
\end{table}

The restoration worked in every run of the left-to-right algorithms: exhaustive and all 60 random runs gave exactly the representative cycles of the \SBA, on both complexes and on both matrices. 
The restoration does real work here: for exhaustive on the boundary matrix of rs\_dsphere only 7,473 of the 22,127 death cycles agree with the \SBA's before it is applied, and none differ afterwards.

Swap and retrospective failed in all 8 runs. Their birth cycles always agree with the \SBA's, but between 1 and 1,089 death cycles differ (0.004\% to 4.9\% of them), which is the failure expected from right-to-left operations. 
The restored columns are still cycles with the same persistence pairs as the \SBA, so only the choice of representative is wrong, not the barcode.

For exhaustive, the restoration is 2 to 3 times faster than running the \SBA from scratch. 
With $q=0$ nothing has to be undone and the time (3.0--6.8~ms) is only the scan of $V$.
For $q>0$ the restoration is 5 to 29 times slower than recomputing: these random reductions are deliberately wasteful and leave $V$ with 6 to 31 times as many nonzero entries as \SBA, and the restoration has to undo all of that. 
Its cost therefore follows the amount of extra work the reduction did, and it pays off when the reduction did a moderate amount, as exhaustive does.

\end{document}